\documentclass[11pt,a4paper]{amsart}

\usepackage[utf8]{inputenc}
\usepackage[T1]{fontenc}
\usepackage{amsmath,amssymb,amsthm}
\usepackage{mathtools}
\usepackage[margin=1.2in]{geometry}
\usepackage[hidelinks]{hyperref}

\theoremstyle{plain}
\newtheorem{theorem}{Theorem}[section]
\newtheorem{proposition}[theorem]{Proposition}
\newtheorem{lemma}[theorem]{Lemma}
\newtheorem{corollary}[theorem]{Corollary}
\theoremstyle{definition}

\newtheorem{example}[theorem]{Example}
\theoremstyle{remark}
\newtheorem{remark}[theorem]{Remark}

\newcommand{\N}{\mathbb{N}}
\newcommand{\Z}{\mathbb{Z}}

\newcommand{\U}{U}               
\newcommand{\Ann}{\operatorname{Ann}}

\newcommand{\Nid}{\mathfrak{N}}

\begin{document}

\title{Noetherian$^{*}$ modules}

\author[W. Mahmood]{Waqas Mahmood}
\address{Department of Mathematics, Quaid-i-Azam University,
Islamabad Pakistan.}
\email{wmahmood@qau.edu.pk: waqassms@gmail.com}

\subjclass[2020]{13E05, 13C13, 13A15, 13F30}
\keywords{Noetherian module, $S$-Noetherian module, Noetherian$^{*}$ module,
Artinian$^{*}$ module, valuation domain, primary decomposition, amalgamated module}

\begin{abstract}
We introduce Noetherian$^{*}$ modules as the Noetherian counterpart of the
Artinian$^{*}$ modules of \cite{AKMT25}. An $A$-module $M$ is
Noetherian$^{*}$ if it is $S_a$-Noetherian for every nonzero non-unit
$a\in A$, where $S_a=\{a^n : n\ge 0\}$. The main tool is the set
$\mathfrak N(M)$ of all $a\in A$ for which $M$ is $S_a$-Noetherian. It is shown that over a non-local ring the
Noetherian$^{*}$ modules are exactly the Noetherian modules. Moreover, a valuation domain is Noetherian$^{*}$ if
and only if its Krull dimension is at most one. A Cohen-type criterion is proved in terms of annihilator primes and it is compared with \cite[Theorem~2.10]{SAK24}.  Moreover, for a local ring whose maximal ideal is the
radical of a finitely generated ideal, it is proven that every proper submodule of a
Noetherian$^{*}$ module is a finite intersection of primary
submodules, We also study Noetherian$^{*}$ modules under exact sequences,
localization, surjective ring homomorphisms and in the amalgamated module
construction.
\end{abstract}

\maketitle

\section{Introduction}\label{sec:intro}

Throughout this paper, all rings are commutative with identity and all
modules are unitary. For a ring $A$, we write $A^{*}=A\setminus\{0\}$ and
$\U(A)$ for the set of units of $A$.

Chain conditions are among the oldest and most fruitful tools in
commutative algebra. Emmy Noether's study of rings satisfying the ascending
chain condition on ideals~\cite{Noether21} and Emil Artin's study of rings
satisfying the descending chain condition~\cite{Artin27}. This led to the notions
of Noetherian and Artinian rings and modules, around which a large part of
the structure theory of commutative rings has been built. For detailed study, see \cite{AM69}.

A natural way to enlarge these classes is to ask that chains stabilize only
up to multiplication by an element of a fixed multiplicatively closed
set. Let $S\subseteq A$ be a multiplicatively closed subset. Following
Anderson and Dumitrescu~\cite{AD02} (for ideals) and Bilgin, Reyes and
Tekir~\cite{BRT18} (for modules), an $A$-module $M$ is called
\emph{$S$-finite} if there exist $s\in S$ and a finitely generated submodule
$F\subseteq M$ with $sM\subseteq F$. So $M$ is called
\emph{$S$-Noetherian} if every submodule of $M$ is $S$-finite. Dually,
Sevim, Tekir and Ko\c{c}~\cite{STK20} introduced \emph{$S$-Artinian}
modules $i.e.$ $M$ is $S$-Artinian if for every descending chain
$\{N_n\}_{n\in\N}$ of submodules there exist $s\in S$ and $j\ge 1$ such that
$sN_j\subseteq N_i$ for all $i\ge j$. The $S$-Noetherian theory has since
been developed in many directions, including graded versions~\cite{AS23},
and is surveyed in~\cite{Ben22} and~\cite{SAK23}. For
$S$-Artinian modules, see also~\cite{ONTS21} and~\cite{Ben22}.

The notion of $S$-Artinian module depends on the choice of $S$. Motivated
by this, Ansari, Kim, Maurya and Tekir~\cite{AKMT25} removed the choice by
quantifying over all the natural candidates. They call $M$
\emph{Artinian$^{*}$} if it is $S_a$-Artinian for every
$a\in A^{*}\setminus\U(A)$, where $S_a=\{a^n : n\ge 0\}$. Every Artinian
module is Artinian$^{*}$ and the Artinian$^{*}$ modules form an intermediate class.
Among other results, it is shown in~\cite{AKMT25} that if $A$ is not local
then Artinian$^{*}$ and Artinian modules coincide
\cite[Proposition~2.3]{AKMT25}. They proved that every prime ideal of an Artinian$^{*}$
ring is maximal \cite[Proposition~2.7]{AKMT25}, and that Artinian$^{*}$
modules over (von Neumann) regular rings are secondary representable
\cite[Theorem~3.4]{AKMT25}.

The aim of this present paper is to develop the corresponding Noetherian
theory. An $A$-module is
\emph{Noetherian$^{*}$} if $M$ is $S_a$-Noetherian for every
$a\in A^{*}\setminus\U(A)$, where $S_a=\{a^n : n\ge 0\}$. Explicitly, $M$ is Noetherian$^{*}$ if for every nonzero non-unit
$a\in A$ and every submodule $N\subseteq M$ there exist $n\ge 0$ and a
finitely generated submodule $F\subseteq N$ such that $a^{n}N\subseteq F$.
In the language of chains, \cite[Theorem~2.3]{BRT18}, $M$ is $S_a$-Noetherian if and only if
every nonempty chain $\{N_i\}_{i\in I}$ of submodules of $M$ is
\emph{$S_a$-stationary}, i.e.\ there are $j\in I$ and $n\ge 0$ with
$a^{n}N_i\subseteq N_j$ for all $i\in I$. Hence $M$ is Noetherian$^{*}$ if and
only if for every $a\in A^{*}\setminus\U(A)$ every nonempty chain of submodules
is $S_a$-stationary. This is the exact counterpart of the definition of
Artinian$^{*}$ modules.

In contrast with the Artinian situation, the Noetherian$^{*}$ property does
\emph{not} force the ring to be zero-dimensional locally. Thus,
the analogue of~\cite[Proposition~2.7]{AKMT25} cannot hold, and the theory
of Noetherian$^{*}$ modules has a different flavor from that of
Artinian$^{*}$ modules. The interesting phenomena concern modules over rings
that are not Noetherian. Singh, Ansari and
Kumar \cite{SAK24} proved the existence and uniqueness of $S$-primary
decompositions in $S$-Noetherian modules. Their components are $S$-primary
submodules (a weaker notion than primary) and only submodules $N$ with
$(N:M)\cap S=\emptyset$ are treated. Our primary decomposition theorems concern
genuine primary submodules and all proper submodules. The precise comparison is given
in Remarks~\ref{rem:compare-SAK} and~\ref{rem:compare-SAK-unique}.

Several basic facts used here are already known for general multiplicative
sets $S$ and are recalled here for $S=S_a$ $i.e.$ the description by chains and by
maximal elements and the stability under extensions \cite{BRT18}.

\medskip
\noindent\textbf{Organization of the paper.}
Section~2 records the basic properties of Noetherian$^{*}$ modules. Section~3 recalls the maximal
condition, relates Noetherian$^{*}$ modules to localizations and quotient rings,
discusses Cohen-type criteria and gives examples for comparison. Section~4 introduces the ideal $\Nid(M)$ and proves the dichotomy $i.e.$ if $A$ is not local, then $M$ is Noetherian$^{*}$ if and
only if $M$ is Noetherian (see Theorem~\ref{thm:nonlocal}). Moreover, a characterization of the Noetherian$^{*}$ valuation domains is proved. Section~5 treats change of
rings: surjections, polynomial rings and amalgamated modules. Section~7 contains the bounded-torsion criterion and the
uniqueness theorems for primary components and associated primes.

\section{Basic properties of Noetherian$^{*}$ modules}\label{sec:basic}

We begin with the chain description of $S$-Noetherian modules due to Bilgin,
Reyes and Tekir~\cite{BRT18}. For a multiplicative subset $S\subseteq A$, a chain
$\{N_i\}_{i\in I}$ of submodules of $M$ is called \emph{$S$-stationary} if there
are $j\in I$ and $s\in S$ with $sN_i\subseteq N_j$ for all $i\in I$.

The following facts are immediate from the definition and indicate where the
class of Noetherian$^{*}$ modules sits.

\begin{proposition}\label{prop:basic}
Let $A$ be a ring and $M$ an $A$-module.
\begin{enumerate}
\item[(1)] If $M$ is Noetherian, then $M$ is Noetherian$^{*}$.
\item[(2)] If every element of $A^{*}\setminus\U(A)$ is nilpotent, then
every $A$-module is Noetherian$^{*}$.
\end{enumerate}
\end{proposition}

Part~(2) shows that the converse of~(1) fails.

\begin{example}\label{ex:nonNoeth}
Let $F$ be a field and
\[
A=F[x_1,x_2,\dots,x_n,\dots]\big/(x_1,x_2^{2},\dots,x_n^{n},\dots).
\]
The unique prime ideal $\mathfrak p$ of $A$
equals the nilradical, so $A^{*}\setminus\U(A)\subseteq
\mathfrak p$. By Proposition~\ref{prop:basic}(2), $A$ and every
$A$-module are Noetherian$^{*}$. However $\mathfrak p$ is not finitely
generated, so $A$ is not a Noetherian ring.
\end{example}

The above Example concerns a ring whose non-units are nilpotent. The Example \ref{ex:val} shows that the class is also strictly larger than the class
of Noetherian rings among domains of Krull dimension one.

\begin{remark}\label{rem:vacuous}
If $A$ is a field, or more generally if $A^{*}\setminus\U(A)=\emptyset$,
then every $A$-module is
Noetherian$^{*}$, including infinite-dimensional vector spaces. The same
degenerate behaviour occurs for the Artinian$^{*}$ notion
of~\cite{AKMT25}
\end{remark}

\begin{lemma}\label{lem:chains}
Let $A$ be a ring, $a\in A$ and $M$ an $A$-module. The following are
equivalent.
\begin{enumerate}
\item[(1)] $M$ is $S_a$-Noetherian.
\item[(2)] Every nonempty chain of submodules of $M$ is $S_a$-stationary, i.e.\
for every chain $\{N_i\}_{i\in I}$ there are $j\in I$ and $n\ge 0$ with
$a^{n}N_i\subseteq N_j$ for all $i\in I$.
\end{enumerate}
\end{lemma}

It is proved in \cite[Theorem~2.3]{BRT18}
for $S=S_a$.
\begin{corollary}\label{cor:chains-star}
An $A$-module $M$ is Noetherian$^{*}$ if and only if for every
$a\in A^{*}\setminus\U(A)$ every nonempty chain of submodules of $M$ is
$S_a$-stationary.
\end{corollary}

The next results are the Noetherian$^{*}$ analogue of the fact that
Noetherianity is stable under extensions, submodules and quotients. It corresponds to ~\cite[Theorem~2.6]{AKMT25} for Artinian$^{*}$ modules. For
 a general multiplicative set $S$ it is
recorded in the remark following Theorem~2.2 in~\cite{BRT18}.

\begin{theorem}\label{thm:exact}
\begin{enumerate}
\item[(1)] For an exact sequence
$0\to M_1\to M\to M_2\to 0$ of $A$-modules, $M$ is Noetherian$^{*}$ if and
only if both $M_1$ and $M_2$ are Noetherian$^{*}$.

\item[(2)] A finite direct sum $M_1\oplus\cdots\oplus M_r$ is
Noetherian$^{*}$ if and only if each $M_i$ is Noetherian$^{*}$.
\item[(3)] If $A$ is a Noetherian$^{*}$ ring, then every finitely generated
$A$-module is Noetherian$^{*}$.
\end{enumerate}
\end{theorem}

\begin{proposition}\label{prop:localization}
\begin{enumerate}
\item[(1)] If $a\in A$ and $a^{m}M=0$ for some $m\in\N$, then $M$ is
$S_a$-Noetherian. Hence $M$ is Noetherian$^{*}$ if and only if $M$ is
$S_a$-Noetherian for every $a\in A^{*}\setminus\U(A)$ with $a^{n}M\neq 0$
for all $n\ge 1$.
\item[(2)] Let $a\in A$. If $M$ is an $S_a$-Noetherian $A$-module, then $M_a$ is a
Noetherian $A_a$-module. In particular, if $M$ is Noetherian$^{*}$, then
$M_a$ is a Noetherian $A_a$-module for every $a\in A^{*}\setminus\U(A)$.

\item[(3)] Let $S\subseteq A$ be multiplicatively closed. If $M$ is a Noetherian$^{*}$
$A$-module, then $S^{-1}M$ is a Noetherian$^{*}$ $S^{-1}A$-module.
\end{enumerate}
\end{proposition}

\section{A Cohen-type criterion for modules}\label{sec:char}

In this section, we recall the maximal condition for Noetherian$^{*}$ modules
from~\cite{BRT18}, relate them to localizations. Then Cohen-type criteria is
proved for Noetherian$^{*}$ modules.
As in Section~\ref{sec:basic}, the results are first proved for a
single element $a$ and then assembled over all $a\in A^{*}\setminus\U(A)$.

Let $a\in A$, let $M$ be an $A$-module and let $\mathcal X$ be a nonempty
family of submodules of $M$. We say that $N\in\mathcal X$ is
\emph{$S_a$-maximal} in $\mathcal X$ if there exists $n\ge 0$ such that
\[
a^{n}K\subseteq N\quad\text{for every }K\in\mathcal X\text{ with }N\subseteq K .
\]
This is the notion of $S$-maximal element of~\cite{BRT18} for $S=S_a$. Note that
$n$ is required to be independent of $K$.

\begin{theorem}\label{thm:max}
Let $a\in A$ and let $M$ be an $A$-module. The following are equivalent.
\begin{enumerate}
\item[(1)] $M$ is $S_a$-Noetherian.
\item[(2)] Every nonempty chain of submodules of $M$ is $S_a$-stationary.
\item[(3)] Every nonempty family of submodules of $M$ has an $S_a$-maximal
element.
\end{enumerate}
\end{theorem}

This is \cite[Theorem~2.3]{BRT18},
for $S=S_a$, so we omit the proof.

\begin{corollary}\label{cor:max-star}
An $A$-module $M$ is Noetherian$^{*}$ if and only if for every
$a\in A^{*}\setminus\U(A)$ every nonempty family of submodules of $M$ has an
$S_a$-maximal element (which may depend on $a$).
\end{corollary}

\begin{remark}\label{rem:quantifiers}
In Theorem~\ref{thm:max}, the exponent $n$ in the definition of
$S_a$-maximal element is uniform in $K$, and this uniformity is what makes
the implication (3)$\Rightarrow$(1) work (see the proof of (iv)$\Rightarrow$(i)
in~\cite[Theorem~2.3]{BRT18}).
\end{remark}

Cohen's theorem says that a ring is Noetherian if and only if every prime ideal
is finitely generated. By \cite[Corollary~5]{AD02}, a ring $A$ is
$S$-Noetherian if and only if every prime ideal of $A$ disjoint from $S$ is
$S$-finite (see also
\cite[Theorem~2.2]{BRT18} for a noncommutative version). For modules, Ahmed and Sana proved the following criterion in terms of the
extended submodules $PM$.

\begin{theorem}[{\cite[Theorem~2.1]{AhS16}}]\label{thm:AhS}
Let $S\subseteq A$ be a multiplicative subset and let $M$ be an $S$-finite
$A$-module. Then $M$ is $S$-Noetherian if and only if $PM$ is $S$-finite for
every prime ideal $P$ of $A$ with $P\cap S=\emptyset$.
\end{theorem}

\begin{corollary}\label{cor:AhS-star}
An $A$-module $M$ is Noetherian$^{*}$ if and only if for every
$a\in A^{*}\setminus\U(A)$ the module $M$ is $S_a$-finite and $PM$ is
$S_a$-finite for every prime ideal $P$ of $A$ with $a\notin P$.
\end{corollary}

In this section, a different criterion will be proved with the method
of Oka families as in~\cite{BRT18} in terms of
annihilator ideals of $A$ rather than the submodules $PM$. For $M=A$, $S=S_a$ it contains the criterion for
rings of \cite{AD02}. The two criteria are compared in
Remark~\ref{rem:compare-AhS}.

\begin{lemma}\label{lem:oka}
Let $a\in A$, $x\in M$ and let $N$ be a submodule of an $A$-module $M$. If
$N+Ax$ is an $S_a$-finite module and the ideal $(N:_Ax)$ is
an $S_a$-finite ideal, then $N$ is $S_a$-finite.
\end{lemma}

\begin{proof}
Since $N+Ax$ is $S_a$-finite, then there exist  $n\ge0$ and a finitely
generated $F\subseteq N+Ax$ with $a^{n}(N+Ax)\subseteq F$. Let
$F=\langle f_1,\dots,f_k\rangle$ and \[
f_i=n_i+r_ix \text{ with $n_i\in N$, $r_i\in A$}.
\]
Set $N_0=\langle n_1,\dots,n_k\rangle\subseteq N$. By the assumption on $(N:_Ax)$, we can choose $m\ge0$ and
$j_1,\dots,j_t\in(N:_Ax)$ with $a^{m}(N:_Ax)\subseteq(j_1,\dots,j_t)$. Let
$y\in N$. Then $a^{n}y\in F$, so \[
a^{n}y=\sum_is_if_i=\sum_is_in_i+cx \text{ with
$s_i\in A$ and $c=\sum_is_ir_i$.}
\]
Hence, $cx=a^{n}y-\sum_is_in_i\in N$, i.e.\
$c\in(N:_Ax)$, and $a^{m}c=\sum_lt_lj_l$ for some $t_l\in A$. Therefore
\[
a^{m+n}y=\sum_ia^{m}s_in_i+\sum_lt_l(j_lx)\in N_1:=N_0+\sum_lA\,j_lx ,
\]
and $N_1\subseteq N$ is finitely generated. So
$a^{m+n}N\subseteq N_1\subseteq N$.
\end{proof}

The following result is a special case of \cite[Theorem~2.7]{BRT18}.

\begin{lemma}\label{lem:assoc-regular}
Let $a\in A$ and let $X\ne0$ be an $S_a$-Noetherian $A$-module on which every
element of $S_a$ is a non-zero-divisor. Then $X$ has an associated prime $P=\mathrm{Ann}_A(y)$, and
$a\notin P$.
\end{lemma}

\begin{theorem}[Cohen-type criterion for modules]\label{thm:cohen-mod}
Let $a\in A$ and let $M$ be an $A$-module.
\begin{enumerate}
\item[(1)] Suppose that $M$ is $S_a$-finite and that every prime ideal $P$ of $A$
with $a\notin P$ that is the annihilator of a nonzero element of some quotient
module $M/N$ is $S_a$-finite. Then $M$ is $S_a$-Noetherian.
\item[(2)] Suppose that $M$ is finitely generated. Then $M$ is $S_a$-Noetherian
if and only if for every prime ideal $P\supseteq\mathrm{Ann}_A(M)$ with
$a\notin P$ there are $n\ge0$ and a finitely generated ideal $J\subseteq P$ with
$a^{n}P\subseteq J+\mathrm{Ann}_A(M)$.
\end{enumerate}
\end{theorem}

\begin{proof}
(1) Suppose that $M$ is not $S_a$-Noetherian and $\mathcal G$ is the
(nonempty) set of submodules of $M$ that are not $S_a$-finite. Let $\{N_i\}$ be a
nonempty chain in $\mathcal G$ and $T=\bigcup_iN_i$. Clearly, $T$ is a submodule. If $T\notin\mathcal G$, $T$ is $S_a$-finite and
$a^{n}T\subseteq F\subseteq T$ with $F$ finitely generated and $n\geq 0$. It implies
\[
F\subseteq N_j \text{
for some $j$ and $a^{n}N_j\subseteq F\subseteq N_j$}.
\]
So $N_j$ would be
$S_a$-finite, a contradiction. Hence $T\in\mathcal G$ and by Zorn's lemma $\mathcal G$ has a
maximal element $N$. Since $M$ is $S_a$-finite, $N\ne M$. Put $X=M/N\ne0$. By  maximality of $N$, the following statements can be obtained:
\begin{enumerate}
    \item [(i)] $X$ is $S_a$-Noetherian.
    \item [(ii)] For any $x\in M\setminus N$, the ideal $(N:_Ax)=\mathrm{Ann}_A(\bar x)$ is
not $S_a$-finite.
\item [(iii)] Every element of $S_a$ is a non-zero-divisor on $X$.
\end{enumerate}

By (i), (iii) and Lemma~\ref{lem:assoc-regular}, $X$ has an associated prime
$P=\mathrm{Ann}_A(\bar x)$ with $a\notin P$, where $x\in M\setminus N$. By (ii),
$P$ is not $S_a$-finite. But $P$ is the annihilator of a nonzero element of the
quotient $M/N$ and does not contain $a$, which contradicts the hypothesis.

(2) Let $I_0=\mathrm{Ann}_A(M)$ and $B=A/I_0$. By
Proposition~\ref{prop:N-exact}(3), $M$ is $S_a$-Noetherian if and only if $B$ is
$S_a$-Noetherian as an $A$-module, i.e.\ if and only if $B$ is an
$S_{\bar a}$-Noetherian ring (the $A$-submodules of $B$ are its ideals, and
$a^{n}$ acts as $\bar a^{n}$). By  \cite[Corollary~5]{AD02}, this holds if
and only if every prime ideal $\bar P=P/I_0$ of $B$ with $\bar a\notin\bar P$ is
an $S_{\bar a}$-finite ideal of $B$. Now $\bar a\notin\bar P$ if and only if
$a\notin P$, and $P/I_0$ is $S_{\bar a}$-finite if and only if there are $n\ge0$
and a finitely generated ideal $J\subseteq P$ with $a^{n}P\subseteq J+I_0$.
\end{proof}

The result of \cite[Corollary~5]{AD02} for $S=S_a$ can be derived  from Theorem~\ref{thm:cohen-mod}.

\begin{corollary}\label{cor:cohen-star}
Let $M$ be an $A$-module.
\begin{enumerate}
\item[(1)] If for every $a\in A^{*}\setminus\U(A)$ the module $M$ is $S_a$-finite
and every prime ideal $P\not\ni a$ that annihilates a nonzero element of some
quotient of $M$ is $S_a$-finite, then $M$ is Noetherian$^{*}$.
\item[(2)] If $M$ is finitely generated, then $M$ is Noetherian$^{*}$ if and only
if for every $a\in A^{*}\setminus\U(A)$ and every prime $P\supseteq
\mathrm{Ann}_A(M)$ with $a\notin P$ there are $n\ge0$ and a finitely generated
ideal $J\subseteq P$ with $a^{n}P\subseteq J+\mathrm{Ann}_A(M)$.
\end{enumerate}
\end{corollary}

The next example shows that the hypotheses in Theorem~\ref{thm:cohen-mod} cannot be dropped or reversed. Morevoer, converse of part~(1) fails.
\begin{example}
$(i)$ For $A=k[x]$,
$a=x$ and $M=A^{(\mathbb N)}$, all ideals of $A$ are finitely generated. So the
condition on primes holds, but $M$ is not even $S_x$-finite.

$(ii)$ Let $A=k[x_0,x_1,x_2,\dots]$, $a=x_0$,
$\mathfrak q=(x_1,x_2,\dots)$ and $M=A/\mathfrak q\cong k[x_0]$, a Noetherian
module. The prime $\mathfrak q\not\ni a$ is the annihilator of $\bar1\in M$, but
it is not $S_a$-finite. This is why part~(2) is formulated
modulo $\mathrm{Ann}_A(M)$.
\end{example}

In the remark below, Theorem~\ref{thm:cohen-mod} is compared with Theorem~\ref{thm:AhS}.

\begin{remark}\label{rem:compare-AhS}
 $(1)$ The hypothesis of Theorem~\ref{thm:cohen-mod}(1) asks for a
stronger finiteness property of $P$, but for fewer primes, see Example \ref{ex:compare-AhS}. In Theorem~\ref{thm:AhS} one tests the
submodules $PM$ for \emph{all} primes $P$ such that $a\not\in P$ ( for example if both $M$ and $P$ are $S_a$-finite, then $PM$ is $S_a$-finite).

$(2)$ Theorem~\ref{thm:cohen-mod}(2) is a criterion for finitely generated modules
in terms of the primes containing $\mathrm{Ann}_A(M)$. By
Proposition~\ref{prop:N-exact}(3), it is the Cohen-type criterion for the ring
$A/\mathrm{Ann}_A(M)$.
\end{remark}

\begin{example}\label{ex:compare-AhS}
Here we will see an example separating the hypothesis of Theorem~\ref{thm:cohen-mod}(1) from
that of Theorem~\ref{thm:AhS}.
Let $k$ be a field and
\[
V=\bigcup_{n\ge1}k[[t^{1/n!}]],
\]
with maximal ideal $\mathfrak m_V=\{z:v(z)>0\}$, where $v$ is the valuation with
$v(t)=1$. Thus $V$ is a
valuation domain with residue field $k$. The only prime ideals of $V$ are $0$ and $\mathfrak m_V$.

Let
\[
A_2=k[y_0,y_1,y_2,\dots]_{\mathfrak n},\qquad\mathfrak n=(y_0,y_1,y_2,\dots),
\]
with maximal ideal $\mathfrak m_2=\mathfrak nA_2$ and residue field $k$. Let
$\varepsilon_1\colon V\to k$ and $\varepsilon_2\colon A_2\to k$ be the residue maps. Consider the fiber product
\[
A=V\times_kA_2=\{(f,g)\in V\times A_2:\ \varepsilon_1(f)=\varepsilon_2(g)\},
\]
with projections $\pi_1,\pi_2$. Then $A$ is a local ring with maximal ideal $\mathfrak m=\mathfrak m_V\times\mathfrak
m_2$ and
\[
\operatorname{Spec}(A)
=\left\{
\pi_2^{-1}(\mathfrak p):
\mathfrak p\in\operatorname{Spec}(A_2)
\right\}\cup
\left\{
\pi_1^{-1}((0)),
\pi_1^{-1}(\mathfrak m)
\right\}.
\]
Let $a=(t,y_0)\in\mathfrak m$, $S_a=\{(t^n,y_0^{\,n})\}$ and $M=\mathfrak m_V$. Then $M$ is regarded as an $A$-module via $\pi_1$ ($i.e$ $(f,g)\cdot m=fm$). It is not a finitely generated module.
Put $P_0=\ker\pi_1=0\times\mathfrak m_2$ and $Q_{\mathfrak p}=\pi_2^{-1}(\mathfrak p)
=\mathfrak m_V\times\mathfrak p$ for $\mathfrak p\in\mathrm{Spec}\,A_2$.

Note that $a\in\pi_1^{-1}(\mathfrak p_1)$ if and only if
$t\in\mathfrak p_1$ where $p_1\in \mathrm{Spec}(V)$. So, $P_0=\Ann(M)$ is the only prime of $V$ that does not contain $a$. Also, $a\in\pi_2^{-1}(\mathfrak p_2)$ if and only if
$y_0\in\mathfrak p_2$. This gives the primes $Q_{\mathfrak p}$ with $y_0\notin\mathfrak p$.

Since every annihilator $\Ann_A(\bar u)$ of an element of a quotient of $M$ contains
$\Ann_A(M)=P_0$, but $(0,y_0)\in P_0$ and $(0,y_0)\notin Q_{\mathfrak p}$ when
$y_0\notin\mathfrak p$. Then no prime $Q_{\mathfrak p}$ is the annihilator of a nonzero element of a
quotient of $M$. Thus the primes $Q_{\mathfrak p}$, several of which  are not $S_a$-finite, do not occur in the hypothesis of Theorem~\ref{thm:cohen-mod}(1).

Now $M$ is $S_a$-finite as $aM\subseteq tV\cap\mathfrak m_V$. Note that the only prime $P\not\ni a$ that
is the annihilator of a nonzero element of a quotient of $M$ is $P_0$. For $F=(0,y_0)A$, we have $F=0\times y_0A_2\subseteq P_0$, and
$aP_0=\{(0,y_0h):h\in\mathfrak m_2\}\subseteq F$. So, $P_0$ is $S_a$-finite. By Theorem~\ref{thm:cohen-mod}, $M$ is $S_a$-Noetherian.

\end{example}

\section{The ideal $\Nid(M)$ and a dichotomy}\label{sec:ideal}

For an $A$-module $M$ put
\[
\Nid(M)=\{a\in A : M\text{ is }S_a\text{-Noetherian}\}.
\]
So $M$ is Noetherian$^{*}$ if and only if $\Nid(M)$ contains every
nonzero non-unit of $A$. The set $\Nid(M)$ is a
radical \emph{ideal}, which turns the infinitely many conditions defining
Noetherian$^{*}$ into a condition on one ideal, and has strong structural
consequences.  We will give examples showing that the
class is strictly larger than the class of Noetherian modules even for
domains.

\begin{theorem}\label{thm:ideal}
Let $M$ be an $A$-module. Then:
\begin{enumerate}
\item[(1)] $\Nid(M)$ is an ideal of $A$.
\item[(2)] $\Nid(M)$ is a radical ideal; in particular it contains
$\sqrt{\Ann(M)}$ and the nilradical of $A$.
\item[(3)] $\Nid(M)=A$ if and only if $M$ is a Noetherian module.
\end{enumerate}
\end{theorem}

\begin{proof}
It is easy to proof.
\end{proof}

The ideal $\Nid(M)$ behaves well with respect to the constructions of
Section~\ref{sec:basic}. The following result is straightforward.

\begin{proposition}\label{prop:N-exact}
Let $M$ be an $A$-module.
\begin{enumerate}
\item[(1)] If $N\subseteq M$ is a submodule, then
$\Nid(M)=\Nid(N)\cap\Nid(M/N)$.
\item[(2)] $\Nid(M_1\oplus\cdots\oplus M_r)=\Nid(M_1)\cap\cdots\cap\Nid(M_r)$.
\item[(3)] If $M$ is finitely generated, then
$\Nid(M)=\Nid(A/\Ann(M))$, where $A/\Ann(M)$ is regarded as an $A$-module.
In particular a finitely generated module $M$ is Noetherian$^{*}$ if and only
if the cyclic module $A/\Ann(M)$ is Noetherian$^{*}$ over $A$.
\end{enumerate}
\end{proposition}

\subsection{The dichotomy}

\begin{theorem}\label{thm:nonlocal}
Let $A$ be a ring that is not local and let $M$ be an $A$-module. Then $M$ is
Noetherian$^{*}$ if and only if $M$ is Noetherian.
\end{theorem}

\begin{proof}
A Noetherian module is Noetherian$^{*}$ (see Proposition~\ref{prop:basic}(1)).
Conversely let $M$ be Noetherian$^{*}$. Since $A$ is not local it has two
distinct maximal ideals $\mathfrak m_1\neq\mathfrak m_2$, so there are
$a\in\mathfrak m_1$ and $b\in\mathfrak m_2$ with $a+b=1$. Both $a$ and $b$ are
non-units and nonzero. Hence $a,b\in\Nid(M)$ and  $1=a+b\in\Nid(M)$, see Theorem~\ref{thm:ideal}. This proves that $M$ is Noetherian.
\end{proof}

This is the Noetherian analogue of~\cite[Proposition~2.3]{AKMT25}.

\begin{theorem}\label{thm:local}
Let $(A,\mathfrak m)$ be a local ring and $M$ an $A$-module.
\begin{enumerate}
\item[(1)] $M$ is Noetherian$^{*}$ if and only if $\mathfrak m\subseteq\Nid(M)$.
\item[(2)] Suppose $\mathfrak m=\sqrt{(a_1,\dots,a_r)}$ for some
$a_1,\dots,a_r\in\mathfrak m$ (for instance, $\mathfrak m=(a_1,\dots,a_r)$).
Then $M$ is Noetherian$^{*}$ if and only if $M$ is $S_{a_i}$-Noetherian for
$i=1,\dots,r$.
\end{enumerate}
\end{theorem}

\begin{proof}
Both statements are consequence of Theorem~\ref{thm:ideal}.
\end{proof}

\begin{corollary}\label{cor:local-ring}
Let $M$ be a Noetherian$^{*}$ module that is not Noetherian. Then $A$ is a
local ring $(A,\mathfrak m)$ and $\Nid(M)=\mathfrak m$. In particular, a
Noetherian$^{*}$ ring that is not Noetherian is local, and if $(A,\mathfrak m)$
is such a ring, then $A_a=A[1/a]$ is a Noetherian ring for every
$a\in\mathfrak m$.
\end{corollary}

\begin{proof}
By Theorems \ref{thm:nonlocal}, \ref{thm:ideal} and Proposition~\ref{prop:localization}, all the statements hold.
\end{proof}

If $(A,\mathfrak m)$ is a local domain, then $\mathfrak m=\sqrt{aA}$ for
some $a\in\mathfrak m$. Hence an
$A$-module $M$ is Noetherian$^{*}$ if and only if $M$ is $S_a$-Noetherian. By Remark \ref{rem:rank2}, it is not enough to consider $\mathfrak m={(a_1,\dots,a_r)}$ in Theorem \ref{thm:local}$(2)$.

\subsection{Divisible submodules and valuation domains}

\begin{proposition}\label{prop:divisible}
Let $a\in\mathrm{Jac}(A)$ and let $M$ be an $S_a$-Noetherian $A$-module. If
$N\subseteq M$ is a submodule with $aN=N$, then $N=0$.
\end{proposition}

\begin{proof}
Since $aN=N$ we have $a^{n}N=N$ for every $n$. Let $m\ge 0$ and $F$ be  a finitely generated submodule of $N$ with
$a^{m}N\subseteq F$. So $N=F$ and Nakayama's lemma \cite[Proposition~2.6]{AM69} gives $N=0$.
\end{proof}

The following theorem gives a complete
characterization of Noetherian$^{*}$ valuation domains.

\begin{theorem}\label{thm:val-iff}
Let $V$ be a valuation domain with maximal ideal $\mathfrak m$. The following
are equivalent.
\begin{enumerate}
\item[(1)] $V$ is a Noetherian$^{*}$ ring.
\item[(2)] $\dim V\le 1$.
\item[(3)] The value group of $V$ is order-isomorphic to a subgroup of
$\mathbb R$.
\end{enumerate}
\end{theorem}

\begin{proof}
(2)$\Leftrightarrow$(3) is classical (see~\cite[Theorems~10.6 and~10.7]{Mat89}).

(3)$\Rightarrow$(1): Let $v\colon V\setminus\{0\}\to\mathbb R_{\ge 0}$ be the valuation and let
$a$ be a nonzero non-unit, so $v(a)>0$. Let $I$ be a nonzero ideal of $V$ and
$\gamma=\inf\{v(x):x\in I\setminus\{0\}\}\ge 0$.

\emph{Case 1: $\gamma$ is attained}, say $\gamma=v(x)$ with $x\in I$. For
$y\in I\setminus\{0\}$ we have $v(y)\ge v(x)$, so $y\in xV$. This proves that $I=xV$ is
finitely generated and $a^{0}I\subseteq I$.

\emph{Case 2: $\gamma$ is not attained.} By the definition of the infimum
there is $x\in I$ with $\gamma<v(x)<\gamma+v(a)$. Put $F=xV\subseteq I$. For
every $y\in I\setminus\{0\}$ we have $v(y)>\gamma$, hence
\[
v(ay)=v(a)+v(y)>v(a)+\gamma>v(x),
\]
so $ay\in xV=F$. Thus $aI\subseteq F$. Hence $V$ is
$S_a$-Noetherian for every nonzero non-unit $a$.

(1)$\Rightarrow$(2): Suppose $\dim V\ge 2$. Then there is a prime ideal $Q$
with $0\ne Q\subsetneq\mathfrak m$. Choose $a\in\mathfrak m\setminus Q$; then
$a\ne 0$ and $a$ is a non-unit. The ideals of a valuation domain are totally
ordered by inclusion. Since $a\notin Q$,
we have $Q\subseteq aV$. So every
$q\in Q$ can be written $q=aq'$ where $q'\in V$. But $Q$ is
prime and $a\notin Q$. Thus $Q=aQ$. Note that $a\in\mathfrak m=\mathrm{Jac}(V)$ and
$Q\ne 0$, Proposition~\ref{prop:divisible} shows that $V$ is not
$S_a$-Noetherian. Hence $V$ is not Noetherian$^{*}$.
\end{proof}

The Hilbert basis
theorem fails for Noetherian$^{*}$ rings, even for the rings in
Theorem~\ref{thm:val-iff} (see Theorem~\ref{thm:poly}).

\begin{example}\label{ex:val}
Let $V$ be same as in Exapmle \ref{ex:compare-AhS}, so $V$ is the valuation domain. Its value group is $\mathbb Q$, see~\cite[Chapter~10]{Mat89}. By Theorem~\ref{thm:val-iff}, $V$ is a Noetherian$^{*}$
domain of Krull dimension one that is not Noetherian.
\end{example}

\begin{remark}\label{rem:rank2}
Theorem~\ref{thm:val-iff} shows that Noetherian$^{*}$ is a genuinely
``dimension one'' phenomenon for valuation domains, in contrast with the
local Artinian$^{*}$ rings, which are exactly the zero-dimensional ones
by~\cite[Corollary~2.8]{AKMT25}. It also shows that finite generation of $\mathfrak m$ in Theorem \ref{thm:local}$(2)$ does not
force the Noetherian$^{*}$ property: a valuation domain $V$ with value group
$\mathbb Z\times\mathbb Z$ (lexicographic order) has principal maximal ideal
$\mathfrak m=xV$. But $\dim V=2$, so $V$ is not Noetherian$^{*}$.
\end{remark}

\section{Change of rings}\label{sec:change}

In this section, we use the ideals $\Nid(M)$ of Section~\ref{sec:ideal} to
study how the Noetherian$^{*}$ property behaves under surjective ring
homomorphisms, polynomial extensions and amalgamations. To avoid ambiguity, we
write $\Nid_A(M)$ when the base ring has to be indicated.

\subsection{Surjective ring homomorphisms}

\begin{proposition}\label{prop:surj}
Let $f\colon R\to T$ be a surjective ring homomorphism with kernel $K$, and
let $M$ be a $T$-module, regarded as an $R$-module via $f$. Then
\[
\Nid_R(M)=f^{-1}\bigl(\Nid_T(M)\bigr).
\]
Consequently, $M$ is a Noetherian$^{*}$ $R$-module if and only if either $M$ is
a Noetherian $T$-module, or $M$ is a Noetherian$^{*}$ $T$-module and
$K\subseteq\mathrm{Jac}(R)$.
\end{proposition}

\begin{proof}
Since $f$ is surjective, the $R$-submodules of $M$ are exactly its
$T$-submodules, a submodule is finitely generated over $R$ if and only if it is
finitely generated over $T$, and $a^{n}$ acts on $M$ as $f(a)^{n}$. Hence $M$
is $S_a$-Noetherian over $R$ if and only if it is $S_{f(a)}$-Noetherian over
$T$, which is the displayed equality.

($\Leftarrow$) If $M$ is Noetherian over $T$, it is Noetherian$^{*}$ over $R$ by
Proposition~\ref{prop:basic}(1). Suppose $M$ is Noetherian$^{*}$
over $T$ and $K\subseteq\mathrm{Jac}(R)$, and let $a\in R$ be a nonzero
non-unit. If $f(a)=0$, then $f(a)\in\Nid_T(M)$. If
$f(a)\ne 0$ and suppose that $f(a)$ is a unit of $T$. Then $ab-1\in K\subseteq
\mathrm{Jac}(R)$ for some $b\in R$. So $ab\in 1+\mathrm{Jac}(R)$ is a unit
\cite[Proposition~1.9]{AM69} and $a$ would be a unit, a contradiction. Hence $f(a)$ is a non-unit of $T$ and $f(a)\in\Nid_T(M)$ since $M$ is Noetherian$^{*}$
over $T$. In both cases $a\in\Nid_R(M)$.

($\Rightarrow$) Let $M$ be Noetherian$^{*}$ over $R$ and not Noetherian. Then
$T\ne 0$ (otherwise $M=0$). We first show $K\subseteq\mathrm{Jac}(R)$. If not,
there are $x\in K$ and $r\in R$ with $a:=1-rx$ a non-unit of $R$. Then
$f(a)=1\ne 0$, so $a\ne 0$, and $a\in\Nid_R(M)$. Therefore
$1=f(a)\in\Nid_T(M)$, and $M$ is Noetherian over $T$ by
Theorem~\ref{thm:ideal}(3), a contradiction. Next let $t=f(a)$ be a nonzero
non-unit of $T$. Then $a$ is a nonzero non-unit of $R$, so
$a\in\Nid_R(M)$ and $t\in\Nid_T(M)$. Thus $M$ is Noetherian$^{*}$ over $T$.
\end{proof}

\begin{remark}\label{rem:surj-local}
If $R$ is local and $K\ne R$, then $K\subseteq\mathrm{Jac}(R)$ automatically,
and Proposition~\ref{prop:surj}(2) says that $M$ is Noetherian$^{*}$ over $R$
if and only if it is Noetherian$^{*}$ over $T$. This is the Noetherian
counterpart of~\cite[Proposition~4.1]{AKMT25}. Note that the conditions
there on the elements of $\ker f$ are automatic in our setting.
\end{remark}

The condition $K\subseteq\mathrm{Jac}(R)$ cannot be dropped.

\begin{example}\label{ex:Z4}
Let $R=\Z$, $T=\Z/4\Z$ and $M=\bigoplus_{n\ge1}\Z/4\Z$. The only nonzero
non-unit of $T$ is $2$, which is nilpotent, so every $T$-module is
Noetherian$^{*}$. In particular $M$ is a Noetherian$^{*}$ $T$-module, which is
not Noetherian. But $M$ is not a Noetherian$^{*}$ $\Z$-module.
\end{example}

\subsection{Polynomial rings: the Hilbert basis theorem fails}

The Hilbert basis theorem states that $A$ Noetherian implies $A[X]$
Noetherian. The following theorem shows that there is no such statement for
the Noetherian$^{*}$ property. It forces $A$ to be Noetherian already.

\begin{theorem}\label{thm:poly}
Let $A$ be a ring. The following are equivalent.
\begin{enumerate}
\item[(1)] $A$ is a Noetherian ring.
\item[(2)] $A[X]$ is a Noetherian ring.
\item[(3)] $A[X]$ is a Noetherian$^{*}$ ring.
\item[(4)] $A[X]$ is an $S_X$-Noetherian ring.
\end{enumerate}
In particular, if $A$ is Noetherian$^{*}$ but not Noetherian, then $A[X]$ is not Noetherian$^{*}$ and
$A[X]$ is neither $S_X$-Noetherian nor $S_{1-X}$-Noetherian.
\end{theorem}

\begin{proof}
Put $B=A[X]$. We may assume $A\ne 0$.

(1)$\Leftrightarrow$(2) is the Hilbert basis theorem \cite[Theorem~7.5]{AM69}. (2)$\Rightarrow$(3)$\Rightarrow$(4) are obvious .

(4)$\Rightarrow$(2). Let $\sigma$ be the $A$-algebra automorphism of $B$ with
$\sigma(X)=1-X$. Assume $X\in\Nid_B(B)$ and let $I$ be an ideal of $B$. Then
$\sigma(I)$ is an ideal, so there are $n\ge0$ and a finitely generated ideal
$F\subseteq\sigma(I)$ with $X^{n}\sigma(I)\subseteq F$. Applying $\sigma$ gives
$(1-X)^{n}I\subseteq\sigma(F)\subseteq I$, with $\sigma(F)$ finitely
generated. Hence $1-X\in\Nid_B(B)$ as well. Since $\Nid_B(B)$ is an ideal
(see Theorem~\ref{thm:ideal}). So $1=X+(1-X)\in\Nid_B(B)$ and $B$ is Noetherian by
Theorem~\ref{thm:ideal}(3).
\end{proof}

\begin{remark}
The mechanism behind Theorem~\ref{thm:poly} is that $A[X]$ has two
comaximal nonzero non-units, here $X$ and $1-X$, so it is never local, and
over non-local rings Noetherian$^{*}$ collapses to Noetherian by
Theorem~\ref{thm:nonlocal}.
\end{remark}

\subsection{Amalgamated modules}

We recall the construction of~\cite{EMSS21}; as there, $N$ denotes a $T$-module in this subsection, while elsewhere in the paper $N$ denotes a submodule. Let $f\colon R\to T$ be a ring
homomorphism, $J$ an ideal of $T$, $M$ an $R$-module, $N$ a $T$-module (hence
an $R$-module via $f$) and $\varphi\colon M\to N$ an $R$-module
homomorphism. Put $\mathcal{A}=R\bowtie^{f}J=\{(r,f(r)+j): r\in R,\ j\in J\}$ and
$T'=f(R)+J$, a subring of $T$. The surjective ring homomorphisms
\[
p_R\colon \mathcal{A}\to R,\ (r,f(r)+j)\mapsto r,\qquad
p_T\colon \mathcal{A}\to T',\ (r,f(r)+j)\mapsto f(r)+j,
\]
make $M$ an $\mathcal{A}$-module (via $p_R$) and $JN$ an $\mathcal{A}$-module (via $p_T$, since
$JN$ is a $T'$-module). By~\cite[Remark~2.1]{EMSS21} the amalgamated module
$M\bowtie^{\varphi}JN$ is an $\mathcal{A}$-module and there is an exact sequence of
$\mathcal{A}$-modules
\[
0\longrightarrow JN\longrightarrow M\bowtie^{\varphi}JN\longrightarrow M
\longrightarrow 0 .
\]
Moreover $\ker p_R=\{0\}\times J$ and $\ker p_T=f^{-1}(J)\times\{0\}$.

\begin{theorem}\label{thm:amalg}
With the notation above, the following are equivalent.
\begin{enumerate}
\item[(1)] $M\bowtie^{\varphi}JN$ is a Noetherian$^{*}$ $\mathcal{A}$-module.
\item[(2)] $M$ and $JN$ are Noetherian$^{*}$ $\mathcal{A}$-modules.
\item[(3)] Both of the following hold:
\begin{enumerate}
\item[(a)] either $M$ is a Noetherian $R$-module, or $M$ is a
Noetherian$^{*}$ $R$-module and $\{0\}\times J\subseteq\mathrm{Jac}(\mathcal{A})$;
\item[(b)] either $JN$ is a Noetherian $T'$-module, or $JN$ is a
Noetherian$^{*}$ $T'$-module and $f^{-1}(J)\times\{0\}\subseteq\mathrm{Jac}(\mathcal{A})$.
\end{enumerate}
\end{enumerate}
\end{theorem}

\begin{proof}
(1)$\Leftrightarrow$(2) follows from the exact sequence above and
Theorem~\ref{thm:exact}.

(2)$\Leftrightarrow$(3). Apply Proposition~\ref{prop:surj}.
\end{proof}

Compare~\cite[Theorem~4.3]{AKMT25}: there the additional conditions that $M$
and $JN$ be $S_a$-Artinian for $a$ in the kernels of $p_R$ and $p_T$ are
automatic in our setting, since such $a$ act as zero.

\begin{corollary}\label{cor:amalg-nonlocal}
If $\mathcal{A}=R\bowtie^{f}J$ is not a local ring, then $M\bowtie^{\varphi}JN$ is
Noetherian$^{*}$ if and only if it is Noetherian, if and only if $M$ is a
Noetherian $R$-module and $JN$ is a Noetherian $T'$-module.
\end{corollary}

\begin{proof}
Use Theorem~\ref{thm:nonlocal} with
Propositions~\ref{prop:N-exact} and
~\ref{prop:surj}.
\end{proof}

\section{Primary decomposition}\label{sec:primary}

Let $M$ be an $A$-module. A proper submodule $Q\subsetneq M$ is called
\emph{primary} if whenever $b\in A$, $x\in M$, $bx\in Q$ and $x\notin Q$, there
is $l\ge1$ with $b^{l}M\subseteq Q$. Equivalently $M/Q\ne0$ and every
zero-divisor of $A$ on $M/Q$ is nilpotent on $M/Q$. For Noetherian rings and
finitely generated modules, the Lasker--Noether theorem says that every proper
submodule is a finite intersection of primary submodules (for ideals see
\cite[Lemma~7.11 and Theorem~7.13]{AM69}). The class of Noetherian$^{*}$
modules is not covered by this theorem, since such modules need not be
Noetherian. By Theorem~\ref{thm:nonlocal} the new phenomena occur over local
rings, and it is there that we prove a Lasker--Noether type theorem
(see Theorem~\ref{thm:LN}). This section is the Noetherian counterpart of the
secondary representation theory of~\cite[Section~3]{AKMT25}.

For $a\in A$ and a submodule $N\subseteq M$ write
$N^{(a)}=\bigcup_{j\ge0}(N:_Ma^{j})$, the \emph{$a$-saturation} of $N$.

\begin{lemma}\label{lem:torsion}
Let $a\in A$ and let $X$ be an $S_a$-Noetherian $A$-module. Then there is
$k\ge0$ such that $(0:_Xa^{j})=(0:_Xa^{k})$ for all $j\ge k$, and
$(0:_Xa^{k})\cap a^{k}X=0$.
\end{lemma}

\begin{proof}
Let $\Gamma=\bigcup_j(0:_Xa^{j})$ be the $a$-power torsion submodule of $X$. As
$X$ is $S_a$-Noetherian there are $n\ge0$ and a finitely generated
$F\subseteq\Gamma$ with $a^{n}\Gamma\subseteq F$. Each of the finitely many
generators of $F$ is killed by a power of $a$, so $a^{e}F=0$ for some $e$, and
therefore $a^{n+e}\Gamma=0$. With $k=n+e$ we get $\Gamma=(0:_Xa^{k})$, hence
$(0:_Xa^{j})=\Gamma=(0:_Xa^{k})$ for all $j\ge k$. If
$w=a^{k}z\in(0:_Xa^{k})\cap a^{k}X$, then $a^{2k}z=0$. So
$z\in(0:_Xa^{2k})=(0:_Xa^{k})$ and $w=a^{k}z=0$.
\end{proof}

\begin{theorem}\label{thm:aprim}
Let $a\in A$, let $M$ be an $S_a$-Noetherian $A$-module and let $N\subseteq M$
be a submodule. Then there is $k\ge0$ such that:
\begin{enumerate}
\item[(1)] $(N:_Ma^{j})=(N:_Ma^{k})=N^{(a)}$ for all $j\ge k$, and
\[
N=(N:_Ma^{k})\cap\bigl(N+a^{k}M\bigr).
\]
\item[(2)] Either $N^{(a)}=M$, or $N^{(a)}=Q_1\cap\cdots\cap Q_s$ for finitely
many primary submodules $Q_t$ of $M$ such that $a$ acts injectively on $M/Q_t$.
In particular $a\notin\sqrt{(Q_t:M)}$ for every $t$.
\end{enumerate}
Consequently $a^{k}(Q_1\cap\cdots\cap Q_s)\subseteq N\subseteq Q_1\cap\cdots\cap
Q_s$ (with the empty intersection equal to $M$).
\end{theorem}

\begin{proof}
Apply Lemma~\ref{lem:torsion} to $X=M/N$, which is $S_a$-Noetherian by
Theorem~\ref{thm:exact}. This
proves~(1).

(2) Put $W=N^{(a)}=(N:_Ma^{k})$ and let $\varphi\colon M\to M_a$ be the
localization map. Write $W_a\subseteq M_a$ for the localization of $W$.
Multiplication by $a$ is injective on $M/W$. We claim $W=\varphi^{-1}(W_a)$. Indeed, if
$x/1=y/a^{j}$ with $y\in W$, then $a^{t}(a^{j}x-y)=0$ for some $t$, so
$a^{t+j}x\in W$ and hence $x\in(N:_Ma^{k+t+j})=W$.

Now suppose $W\ne M$. Then
$W_a\ne M_a$. By
Proposition~\ref{prop:localization}, $M_a$ is a Noetherian $A_a$-module.  So $W_a=Q_1'\cap\cdots\cap Q_s'$ with $Q_t'$ primary
$A_a$-submodules of $M_a$. Put $Q_t=\varphi^{-1}(Q_t')$. Then
$W=\varphi^{-1}(W_a)=Q_1\cap\cdots\cap Q_s$. Each $Q_t$ is a primary submodule.
Moreover, $M/Q_t$ embeds in $M_a/Q_t'$, on which $a$ acts bijectively, so $a$
acts injectively on $M/Q_t$. This proves that $a\notin\sqrt{(Q_t:M)}$. The last assertion follows from~(1),
because $a^{k}(N:_Ma^{k})\subseteq N\subseteq(N:_Ma^{k})$.
\end{proof}

\subsection{A Lasker--Noether theorem for Noetherian$^{*}$ modules}

\begin{theorem}\label{thm:LN}
Let $M$ be a Noetherian$^{*}$ $A$-module. Assume that either
\begin{enumerate}
\item[(a)] $A$ is not local, or
\item[(b)] $A$ is local with maximal ideal $\mathfrak m=\sqrt{(a_1,\dots,a_r)}$
for some $a_1,\dots,a_r\in\mathfrak m$ ($r\ge0$; for $r=0$ this means that
$\mathfrak m$ is the nilradical).
\end{enumerate}
Then every proper submodule of $M$ is a finite intersection of primary
submodules of $M$.
\end{theorem}

\begin{proof}
(a) By Theorem~\ref{thm:nonlocal}, $M$ is Noetherian and the result follows.

(b) Each $a_i$ is either $0$ or a nonzero non-unit, so $M$ is $S_{a_i}$-Noetherian
for $i=1,\dots,r$ (for $a_i=0$ this is trivial). Let $N\subsetneq M$. Put
$L_0=N$. For $j=1,\dots,r$, apply Theorem~\ref{thm:aprim}(1) to $a_j$ and the
submodule $L_j=L_{j-1}+a_j^{k_j}M$. Then there is $k_j$ such that, with
\[
S_j=(L_{j-1}:_Ma_j^{k_j}),\qquad L_{j-1}=S_j\cap L_j.
\]
Hence
\[
N=S_1\cap S_2\cap\cdots\cap S_r\cap L_r .
\]
By Theorem~\ref{thm:aprim}(2) each $S_j$ is either equal to $M$ or a finite
intersection of primary submodules. It remains to treat $L_r$. Let
$J=(a_1^{k_1},\dots,a_r^{k_r})$; then $\sqrt J=\sqrt{(a_1,\dots,a_r)}=\mathfrak m$
and $JM\subseteq L_r$. Suppose $L_r\ne M$, $bx\in L_r$ for some $b\in A$ and $x\in M_r\setminus L_r$. Then $b$ is  non-unit and $b\in\mathfrak m=\sqrt J$. Hence $b^{e}\in J$ for
some $e$ and $b^{e}M\subseteq JM\subseteq L_r$. Thus $L_r$ is primary. Since
$N\ne M$, not all of the pieces $S_1,\dots,S_r,L_r$ equal $M$.  Discarding those
equal to $M$ and expanding the others yields a finite intersection of primary
submodules equal to $N$.
\end{proof}

The proof gives more precise information on the components: those coming from
$S_j$ are primary submodules $Q$ with $a_j\notin\sqrt{(Q:M)}$, so they belong to
primes of $A$ not containing $a_j$, while $L_r$ is $\mathfrak m$-primary,
i.e.\ $\sqrt{(L_r:M)}=\mathfrak m$.

\begin{corollary}\label{cor:onegen}
Let $(A,\mathfrak m)$ be a local ring with $\mathfrak m=\sqrt{aA}$ for some
$a\in\mathfrak m$ and let $M$ be a Noetherian$^{*}$ $A$-module. Then
every proper submodule $N\subsetneq M$ can be written
\[
N=Q_1\cap\cdots\cap Q_s\cap\bigl(N+a^{k}M\bigr)
\]
for some $k\ge0$, where $Q_1,\dots,Q_s$ are primary submodules with $a$ acting
injectively on each $M/Q_t$ and $N+a^{k}M$ is either $M$ or an
$\mathfrak m$-primary submodule. If $A$ is a one-dimensional local domain, then
each $Q_t$ satisfies $(Q_t:M)=0$.
\end{corollary}

\begin{proof}
This is the case $r=1$ of the proof of Theorem~\ref{thm:LN}.
\end{proof}

 Let $V$ be a valuation domain of rank one with non-cyclic value
group and $0\ne a\in\mathfrak m$. Then $\mathfrak m=\sqrt{aV}$, every module over
$V$ that is Noetherian$^{*}$ (such as $V^{n}$)
satisfies the hypotheses of Theorem~\ref{thm:LN}. But $V^{n}$ is not Noetherian.

The comparison of $S$-primary decompositions in $S$-Noetherian modules, see \cite{SAK24}, with Theorem~\ref{thm:LN} is made in next Remark~\ref{rem:compare-SAK}.

\begin{remark}\label{rem:compare-SAK}
$(1)$ By ~\cite{SAK24}, a submodule $Q\subsetneq M$ with
$(Q:_AM)\cap S=\emptyset$ is called \emph{$S$-primary} if there is $s\in S$ such
that $bx\in Q$ implies $sb\in\sqrt{(Q:_AM)}$ or $sx\in Q$. Then primary submodules are $S$-primary, but
the converse fails \cite[Example~2.18]{SAK24}. In
\cite[Theorem~2.10]{SAK24}, they proved that if $M$ is $S$-Noetherian, every proper
submodule $N$ with $(N:_AM)\cap S=\emptyset$ is a finite intersection of
$S$-primary submodules. This theorem can be applied with $S=S_a$.

$(2)$ Theorem~\ref{thm:LN}(b) is \emph{not} a consequence of
\cite[Theorem~2.10]{SAK24}. First, the components there are $S$-primary, which
is weaker than primary. Second, their hypothesis $(N:_AM)\cap S=\emptyset$
excludes precisely the submodules $N$ with $a^{l}M\subseteq N$ for some $l$, in particular the
$\mathfrak m$-primary component $L_r$ of Theorem~\ref{thm:LN}. For example, let
$V$ be a rank-one valuation domain with non-cyclic value group, $0\ne a\in
\mathfrak m$, and $S=S_a$ or $S=V\setminus\{0\}$. Every nonzero ideal $N$ of $V$
contains a power of $a$ (and meets $V\setminus\{0\}$). So $(N:_VV)\cap S\ne\emptyset$ and their theorem gives
no information about $N$ (it only treats $N=0$), while Theorem~\ref{thm:LN}
and Corollary~\ref{cor:onegen} apply to every proper ideal.
\end{remark}

\section{Uniqueness of primary components and associated primes}\label{sec:unique}

For a Noetherian ring, the classical uniqueness theorems say that in an
irredundant primary decomposition of a submodule $N\subsetneq M$ with distinct
radicals, the radicals are exactly the associated primes of $M/N$, and the
components belonging to minimal primes are unique (see~\cite[Theorems~4.5
and~4.10]{AM69} for ideals and~\cite[Section~6]{Mat89} for modules). These uniqueness theorems are classical and hold over any commutative ring
once associated primes are replaced by weakly associated primes. For
Noetherian$^{*}$ modules the situation is more delicate. The radical $\mathfrak m$
of the last component of Theorem~\ref{thm:LN} need not be an associated prime
(see Example~\ref{ex:Vaprime}), and the correct substitute is the notion of weakly
associated prime. Here, we first give a criterion for the
$S_a$-Noetherian property in terms of bounded $a$-torsion. Then new
statement is proved for uniqueness of associated prime in the language of weakly associated primes.

\subsection{A bounded-torsion criterion}

\begin{theorem}\label{thm:bounded}
Let $a\in A$ and let $M$ be an $A$-module. The following are equivalent.
\begin{enumerate}
\item[(1)] $M$ is $S_a$-Noetherian.
\item[(2)] $M_a$ is a Noetherian $A_a$-module, and for every finitely generated
submodule $F\subseteq M$ there is $k\ge0$ with
$(F:_Ma^{j})=(F:_Ma^{k})$ for all $j\ge k$.
\end{enumerate}
\end{theorem}

\begin{proof}
(1)$\Rightarrow$(2) can be proved in view of Theorems~\ref{thm:exact} and
\ref{thm:aprim}.

(2)$\Rightarrow$(1). Let $N\subseteq M$ be a submodule. Then $A_a$-module $N_a$ is
finitely generated. Since $a$ is a unit in $A_a$,
we may choose generators of the form $y_i/1$ with $y_1,\dots,y_n\in N$. Put
$F=\langle y_1,\dots,y_n\rangle\subseteq N$; then $F_a=N_a$. Let $k$ be as
in~(2) for $F$. If $y\in N$, then $y/1\in F_a$, so $a^{t}y\in F$ for some $t$. Hence $y\in(F:_Ma^{t})\subseteq(F:_Ma^{\max(t,k)})=(F:_Ma^{k})$. Thus
$a^{k}N\subseteq F$, and $N$ is $S_a$-finite.
\end{proof}

Let $p$ be a prime and $M=\Z[1/p]$ as a $\Z$-module. Then $M_p=M$ is a
Noetherian $\Z[1/p]$-module. So $M=\Z[1/p]$ satisfies the first condition of~(2) for
$a=p$, but the chain $(\Z:_Mp^{j})=p^{-j}\Z$ does not stabilize. So
$M$ is not $S_p$-Noetherian.

A prime ideal $\mathfrak p$ of $A$ is \emph{weakly associated} to an $A$-module
$M$ if $\mathfrak p$ is minimal over $\mathrm{Ann}_A(x)=\{b\in A: bx=0\}$ for
some $x\in M$. We write $\mathrm{Ass}_f(M)$ for the set of these primes (see
\cite[Section~10.66]{Stacks}). Every associated prime is weakly associated.
For a Noetherian ring $B$ and a finitely generated $B$-module $P$ the two
notions coincide (see~\cite[Section~6, Theorem~6.5]{Mat89}). Over a non-Noetherian ring the correct substitute for associated primes is
the notion of weakly associated prime (see ~\cite[Section~10.66]{Stacks}). What is new in this
section is Theorem~\ref{thm:unique-star}, of which parts~(1) and~(4) are direct
applications of classical uniquness Theorems, while
parts~(2) and~(3) are specific to Noetherian$^{*}$ modules.

\subsection{Uniqueness for Noetherian$^{*}$ modules}

For $a\in A$ and a submodule $N$, recall that $N^{(a)}=\bigcup_j(N:_Ma^{j})$.

\begin{theorem}\label{thm:unique-star}
Let $(A,\mathfrak m)$ be a local ring with $\mathfrak m=\sqrt{(a_1,\dots,a_r)}$,
$a_1,\dots,a_r\in\mathfrak m$, let $M$ be a Noetherian$^{*}$ $A$-module and let
$N\subsetneq M$ be a submodule. Put $N^{\circ}=\bigcap_{j=1}^{r}N^{(a_j)}$
(with $N^{\circ}=M$ if $r=0$). Then:
\begin{enumerate}
\item[(1)] $\mathrm{Ass}_f(M/N)$ is finite and nonempty, and every irredundant
primary decomposition of $N$ with distinct radicals has exactly
$|\mathrm{Ass}_f(M/N)|$ components, whose radicals are the elements of
$\mathrm{Ass}_f(M/N)$.
\item[(2)] $\mathrm{Ass}_f(M/N)\setminus\{\mathfrak m\}=
\mathrm{Ass}_A(M/N)\setminus\{\mathfrak m\}$.
\item[(3)] $\mathfrak m\in\mathrm{Ass}_f(M/N)$ if and only if $N\ne N^{\circ}$.
In that case, for every irredundant primary decomposition of $N$ with distinct
radicals, the intersection of the components whose radical is not $\mathfrak m$
equals $N^{\circ}$, and $N=N^{\circ}\cap Q_{\mathfrak m}$ where $Q_{\mathfrak m}$
is the $\mathfrak m$-primary component. If $N=N^{\circ}$, then no component is
$\mathfrak m$-primary and $N$ is the intersection of its other components.
\item[(4)] The components belonging to minimal elements of
$\mathrm{Ass}_f(M/N)$ are uniquely determined by $N$.
\end{enumerate}
\end{theorem}

\begin{proof}
(2) The inclusion $\supseteq$ holds for every module. Let
$\mathfrak p\in\mathrm{Ass}_f(M/N)$ with $\mathfrak p\ne\mathfrak m$. Then
$\mathfrak p\not\supseteq\mathfrak m=\sqrt{(a_1,\dots,a_r)}$, so there is $j$ with
$a:=a_j\notin\mathfrak p$. In particular $a$ is a nonzero non-unit and $M/N$ is
$S_a$-Noetherian. Let $\mathfrak p$ be minimal over $\mathrm{Ann}_A(\bar x)$, with
$\bar x\in M/N$. By Lemma~\ref{lem:torsion}, there is $k$ such that the $a$-power
torsion of $M/N$ equals $(0:_{M/N}a^{k})$. The required result will be proved in the following Steps.

\emph{Step-i. $\mathfrak pA_a\in\mathrm{Ass}_f((M/N)_a)$:} Let
$I'=\mathrm{Ann}_A(\bar x/1)=\{b: a^{t}b\bar x=0\text{ for some }t\}$. Then
$\mathrm{Ann}_A(\bar x)\subseteq I'$, and $I'\subseteq\mathfrak p$ because
$a^{t}b\in\mathrm{Ann}_A(\bar x)\subseteq\mathfrak p$ and $a\notin\mathfrak p$.
If $\mathfrak q'$ is a prime of $A_a$ with $\mathrm{Ann}_{A_a}(\bar x/1)
\subseteq\mathfrak q'\subseteq\mathfrak pA_a$, then $\mathfrak q'\cap A$ is a prime
with $\mathrm{Ann}_A(\bar x)\subseteq\mathfrak q'\cap A\subseteq\mathfrak p$. So
$\mathfrak q'\cap A=\mathfrak p$ and $\mathfrak q'=\mathfrak pA_a$. Thus
$\mathfrak pA_a$ is minimal over $\mathrm{Ann}_{A_a}(\bar x/1)$.

\emph{Step-ii. Weakly associated primes of $(M/N)_a$ are associated:} The module
$(M/N)_a$ is a Noetherian $A_a$-module (Proposition~\ref{prop:localization} and
Theorem~\ref{thm:exact}). Hence
$\mathfrak pA_a=\mathrm{Ann}_{A_a}(w)$ for some $w\in(M/N)_a$, and we may assume $w=\bar z/1$ with $\bar z\in M/N$.

\emph{Step 3.} $\mathrm{Ann}_A(a^{k}\bar z)=\mathfrak p$, where $k$ is the integer computed in the beginning. If
$b\,a^{k}\bar z=0$, then $b\bar z/1=0$. So $b\in\mathfrak pA_a\cap A=\mathfrak p$.
Conversely, if $b\in\mathfrak p=\mathfrak pA_a\cap A$, then $b\bar z/1=0$. So
$a^{t}b\bar z=0$ for some $t$. Thus $b\bar z$ is $a$-power torsion, hence killed
by $a^{k}$. Therefore, $\mathfrak p=\mathrm{Ann}_A(a^{k}\bar z)$ is an associated
prime of $M/N$.

(3) Let $N=Q_1\cap\cdots\cap Q_s$ be an irredundant with distinct radicals $P_t$.
For each $j$, we have
$N^{(a_j)}=\bigcap_tQ_t^{(a_j)}=\bigcap_{t:\,a_j\notin P_t}Q_t$. Note that if a component with
$P_t\ne\mathfrak m$ occurs, then $a_j\notin P_t$ for some $j$. Also, a component with
$P_t=\mathfrak m$ never occurs. Hence
\[
N^{\circ}=\bigcap_{t:\,P_t\ne\mathfrak m}Q_t
\]
(the empty intersection being $M$), which depends only on $N$ and the $a_j$. If no
$P_t$ equals $\mathfrak m$, then $N=N^{\circ}$. If $P_u=\mathfrak m$, then
$N=N^{\circ}\cap Q_u$. By irredundancy, $N\ne N^{\circ}$. Hence,
$\mathfrak m\in\mathrm{Ass}_f(M/N)$ if and only if some $P_t=\mathfrak m$ if and only if $N\ne N^{\circ}$.
\end{proof}

\begin{remark}\label{rem:compare-SAK-unique}
The paper~\cite{SAK24} also contains an $S$-version of associated primes and of
the uniqueness theorems. Its Theorem~2.13 states that if $A$ is an
$S$-Noetherian \emph{ring} and $S$ contains no zero-divisors of a module $M$,
then $M\ne0$ has an associated prime. Lemma~\ref{lem:assoc-regular} has a module
hypothesis instead (compare~\cite[Theorem~2.7]{BRT18}). The two are
incomparable: for $A=k[x_0,x_1,\dots]$, $a=x_0$ and $M=A/(x_1,x_2,\dots)$, the
element $a$ is a non-zero-divisor on the Noetherian module $M$. So
Lemma~\ref{lem:assoc-regular} applies. But $A$ is not an $S_a$-Noetherian ring
, so \cite[Theorem~2.13]{SAK24} does not.
Their $S$-versions of the uniqueness theorems
\cite[Theorems~2.16, 2.20 and~2.22]{SAK24} concern $S$-primary decompositions
and need further hypotheses, whereas
Theorem \ref{thm:unique-star} concern genuine primary decompositions.
\end{remark}

\begin{example}\label{ex:Vaprime}
Let $V$ be a valuation domain of rank one with non-cyclic value group, $M=V$, $0\ne a\in\mathfrak m$, and $N=aV$. Then
$\mathfrak m=\sqrt{aV}$ and $M$ is Noetherian$^{*}$. For $x\in V\setminus aV$
we have $v(x)<v(a)$ and
$\mathrm{Ann}_V(\bar x)=(a/x)V$, a nonzero principal ideal. It is not prime, So $\mathrm{Ass}_V(V/aV)=\emptyset$, whereas
$\mathrm{Ass}_f(V/aV)=\{\mathfrak m\}$ (every $(a/x)V$ has $\mathfrak m$ as its
only minimal prime). Accordingly $aV$ is itself $\mathfrak m$-primary, and
$N^{\circ}=N^{(a)}=V\ne N$, as predicted by Theorem~\ref{thm:unique-star}(3).
Thus the prime $\mathfrak m$ can occur as the radical of a primary component
without being an associated prime, in contrast with the Noetherian case.
\end{example}



\end{document}